\documentclass[11pt,a4paper,reqno]{amsart}
\usepackage{amsmath,amssymb,amsthm}
\usepackage[T1]{fontenc}
\usepackage{lmodern}
\usepackage[expansion=false]{microtype}
\usepackage[a4paper,textwidth=396pt,textheight=642pt,centering]{geometry}
\usepackage[hidelinks,unicode]{hyperref}
\hypersetup{pdftitle={A single-point criterion for spectra of the middle-fourth Cantor measure},
 pdfauthor={Yi-Qiu Mao, Zhen Ouyang and Zhi-Yi Wu}}

\numberwithin{equation}{section}
\allowdisplaybreaks[1]
\newcommand{\R}{\mathbb R}
\newcommand{\Z}{\mathbb Z}
\newcommand{\C}{\mathbb C}
\newcommand{\wh}{\widehat}

\newcommand{\supp}{\operatorname{supp}}
\newcommand{\spn}{\operatorname{span}}
\newcommand{\ii}{\mathrm i}
\newtheorem{theorem}{Theorem}[section]
\theoremstyle{remark}
\newtheorem{remark}[theorem]{Remark}
\makeatletter
\@namedef{subjclassname@2020}{\textup{2020} Mathematics Subject Classification}
\makeatother

\title[A single-point criterion for the middle-fourth Cantor measure]
{A single-point criterion for spectra of the middle-fourth Cantor measure}
\author{Yi-Qiu Mao}
\address{Y.-Q. Mao, School of Mathematics and Information Science, Guangzhou University,\newline
Guangzhou 510006, P.~R.~China}
\email{yqmao@gzhu.edu.cn}
\author{Zhen Ouyang}
\address{Z. Ouyang, School of Mathematics and Information Science, Guangzhou University,
Guangzhou, 510006, P.~R.~China}
\email{19573522592@163.com}
\author{Zhi-Yi Wu}
\address{Z.-Y. Wu, School of Mathematics and Information Science, Guangzhou University,\newline
Guangzhou 510006, P.~R.~China}
\email{zhiyi\_wu2021@163.com}

\begin{document}
\begin{abstract}
Let $\Lambda$ be an orthogonal set of the standard middle-fourth Cantor measure
$\mu_4$ with $0\in\Lambda$. We show that in the Jorgensen--Pedersen
criterion for completeness (i.e., for $\Lambda$ to be a spectrum of $\mu_4$) it suffices to check the equality
$\sum_{\lambda\in\Lambda}|\wh\mu_4(t+\lambda)|^2=1$ at a single
prescribed point, say $t=1/2$. The points for which this holds for every such $\Lambda$ are
exactly the nonintegers. At the origin the equality
always holds. In this case the vanishing of the second derivative
of the sum is necessary and sufficient for completeness.
\end{abstract}
\maketitle

\section{Introduction}
Let $\mu$ be a compactly supported Borel probability measure on $\R$. Write \(e_\lambda(x)=e^{2\pi\ii\lambda x}\). A set $\Lambda\subset\R$ is called an \emph{orthogonal set} of $\mu$
if the functions $e_\lambda$, $\lambda\in\Lambda$, are mutually
orthogonal in $L^2(\mu)$. If they form an orthonormal basis, we call
$\Lambda$ a \emph{spectrum} of $\mu$.

Suppose that $\Lambda$ is an orthogonal set of $\mu$. Put $Q_\Lambda(t)=\sum_{\lambda\in\Lambda}|\wh\mu(t+\lambda)|^2$, where $\wh\mu(t)=\int e^{2\pi\ii tx}\,\mathrm{d}\mu(x)$.  Let $P_\Lambda$ be the orthogonal projection onto $V_\Lambda:=\overline{\spn}\{e_\lambda:\lambda\in\Lambda\}$. By Bessel's inequality,
\begin{equation}\label{eq:Q}
 Q_\Lambda(t)=\sum_{\lambda\in\Lambda}
 |\langle e_{-t},e_\lambda\rangle|^2
 =\|P_\Lambda e_{-t}\|^2\le 1,\qquad t\in\R.
\end{equation}
Equality at $t$ means precisely that $e_{-t}\in V_\Lambda$. Since
the exponentials $e_{-t}$, $t\in\R$, span a dense subspace of
$L^2(\mu)$ by the Stone--Weierstrass theorem, we have the
Jorgensen--Pedersen criterion \cite{JP} in the following form
\begin{equation*}\tag{JP}\label{eq:JP}
 \Lambda\text{ is a spectrum of }\mu
 \quad\Longleftrightarrow\quad
 Q_\Lambda(t)=1\quad\text{for all }t\in\R.
\end{equation*}

How many points $t$ do we need in \eqref{eq:JP}? The same argument
works on any set $T$ for which $\{e_{-t}:t\in T\}$ has dense linear
span \cite[Theorem~1.2]{DHL}. Also, $Q_\Lambda$ has an entire extension
\cite{JP,DHL}. Thus, on the line, any set with a finite accumulation
point will do. Neither argument tells us whether a single point
will suffice.

For a nonempty finite set $A$ let $\delta_A$ assign mass $1/\#A$
to each point of $A$. We consider the
middle-fourth Cantor measure
\begin{equation}\label{eq:mu}
 \mu_4=\delta_{4^{-1}\{0,2\}}*\delta_{4^{-2}\{0,2\}}*\cdots .
\end{equation}
In 1998 Jorgensen and Pedersen \cite{JP} found a spectrum of $\mu_4$,
namely
\begin{equation}\label{eq:Gamma}
 \Gamma=\left\{\sum_{k=0}^n4^k\varepsilon_k:
          \varepsilon_k\in\{0,1\},\ n\ge0\right\}.
\end{equation}
This gave the first example of a singular continuous measure admitting an
orthonormal basis of exponentials. Dutkay, Han and Sun
\cite[Theorem~3.3 and Proposition~4.9]{DHS} described all maximal
orthogonal sets for $\mu_4$ by means of labelings of the binary tree
and gave an example of a maximal orthogonal set which is incomplete.
Dai \cite{Dai} gave a sufficient condition for completeness in terms
of a uniform bound on the minimal level differences in the tree. For a revised sufficient condition
in terms of good paths, see Fu and Liu
\cite[Theorem~1.2 and Example~3.7]{FL}.

We call an orthogonal set \emph{normalized} if it contains $0$.
Multiplying all the exponentials by $e_{-\lambda_0}$, where
$\lambda_0\in\Lambda$, amounts to replacing $\Lambda$ by
$\Lambda-\lambda_0$. This preserves orthogonality and completeness.

\begin{theorem}\label{thm:point}
Let $\Lambda$ be a normalized orthogonal set of $\mu_4$. Fix any
$t\in\R\setminus\Z$. Then
\[
 \Lambda\text{ is a spectrum of }\mu_4
 \quad\Longleftrightarrow\quad Q_\Lambda(t)=1.
\]
In particular, it suffices to check that
\begin{equation}\label{eq:half}
 \sum_{\lambda\in\Lambda}
      \left|\wh\mu_4\left(\lambda+\frac12\right)\right|^2=1.
\end{equation}
\end{theorem}

The point $1/2$ in \eqref{eq:half} is independent of $\Lambda$.
Thus if the linear combinations of the $e_\lambda$, $\lambda\in\Lambda$,
approximate the one function $e^{-\pi\ii x}$ in $L^2(\mu_4)$, they
approximate every function in $L^2(\mu_4)$.

No integer has this property. In fact, given $m\in\Z$, take $b=1$
if $m$ is even and $b=4$ if $m$ is odd. Then $b\in\Gamma$ and
$m+b$ is odd. The first factor in \eqref{eq:mu} gives
$\wh\mu_4(m+b)=0$. Hence
\[
 Q_{\Gamma\setminus\{b\}}(m)
   =Q_\Gamma(m)-|\wh\mu_4(m+b)|^2=1,
\]
although $e_b$ is orthogonal to all the remaining exponentials.
The normalization is also needed for a fixed real test point. Indeed,
$Q_{\{-t\}}(t)=1$ for every $t\in\R$.

The measure also plays a role here. For example, let
$\mathrm{d}\mu=\frac12\,\mathrm{d}x$ on $[0,2]$ and $\Lambda=\{0,-1/2\}$. Then
$\Lambda$ is normalized and orthogonal, and $Q_\Lambda(1/2)=1$,
although $V_\Lambda$ has dimension two.

We believe that our results hold for more general self-similar measures in one dimension; to keep the
exposition simple, we restrict ourselves here to the model case
$\mu_4$, for which we give a direct proof. Dutkay, Han and Sun
\cite[Proposition~5.1]{DHS} showed that the even and odd parts of a
normalized spectrum, suitably translated and rescaled, are again
spectra. Here we start with an orthogonal set and an equality at one point.
The same equality holds on both branches, at two new points. We shall
see how to use these equalities to recover \eqref{eq:JP}.

\section{Proof of the single-point criterion}

It follows from \eqref{eq:mu} that
\begin{equation}\label{eq:self}
 \int f\,\mathrm{d}\mu_4=\frac12\int\left\{f\left(\frac y4\right)
                +f\left(\frac{y+2}4\right)\right\}\,\mathrm{d}\mu_4(y).
\end{equation}
In particular,
\[
 \wh\mu_4(t)=\frac{1+e^{\pi\ii t}}2\,\wh\mu_4(t/4).
\]
Since $\wh\mu_4(t/4^n)\to1$, the real zeros of $\wh\mu_4$ are precisely
\begin{equation}\label{eq:zeros}
 \mathcal Z=\bigcup_{k\ge0}4^k(2\Z+1),\qquad
 \mathcal Z\cap 2\Z=4\mathcal Z.
\end{equation}
Let $\Lambda$ be a normalized orthogonal set. For distinct
$\lambda,\lambda'\in\Lambda$ we have
$\wh\mu_4(\lambda-\lambda')=0$. Taking $\lambda'=0$ gives
$\Lambda\subset\Z$. By \eqref{eq:zeros}, two distinct frequencies
of the same parity have difference in $4\mathcal Z$. Thus the even
ones are multiples of four and the odd ones are congruent modulo four.

Choose an odd $a\in\Lambda$ if there is one, and put $a=1$ otherwise.
Write
\begin{equation}\label{eq:split}
 \Lambda=4\Lambda_0\cup(a+4\Lambda_1).
\end{equation}
By \eqref{eq:zeros}, $\Lambda_0$ and $\Lambda_1$ are orthogonal sets
for $\mu_4$, and each nonempty set contains $0$. We take
$V_\varnothing=\{0\}$ and $Q_\varnothing=0$.
For $k\in\Lambda_0$ we have
\[
 |\wh\mu_4(t+4k)|^2
 =\cos^2(\pi t/2)\,|\wh\mu_4(t/4+k)|^2 .
\]
For $k\in\Lambda_1$ we replace $t$ by $t+a$ and use
$\cos^2(\pi(t+a)/2)=\sin^2(\pi t/2)$. Hence
\begin{equation}\label{eq:two}
 Q_\Lambda(t)=\cos^2\frac{\pi t}2\,Q_{\Lambda_0}\left(\frac t4\right)
       +\sin^2\frac{\pi t}2\,Q_{\Lambda_1}\left(\frac{t+a}4\right).
\end{equation}
For the set $\Gamma$ in \eqref{eq:Gamma} one can take $a=1$ and
$\Lambda_0=\Lambda_1=\Gamma$. Compare \cite[Section~5]{JP} and the
proof of \cite[Proposition~5.1]{DHS}.

If \eqref{eq:half} holds, then
\[
 1=\frac12 Q_{\Lambda_0}\left(\frac18\right)
    +\frac12 Q_{\Lambda_1}\left(\frac{1+2a}8\right).
\]
By \eqref{eq:Q} both numbers being averaged are at most one, so
both equal one.
In particular, the odd part cannot be empty. The two new arguments
are again nonintegers, so the same argument applies to each part.

\begin{proof}[Proof of Theorem~\ref{thm:point}]
Suppose that $t\notin\Z$ and $Q_\Lambda(t)=1$. The two weights in
\eqref{eq:two} are positive and have sum one. Hence
\begin{equation}\label{eq:pass}
 Q_{\Lambda_0}(t/4)=Q_{\Lambda_1}((t+a)/4)=1.
\end{equation}
Both sets are nonempty, hence normalized. Both arguments are nonintegers.

Fix $s\in\R$ and define $D_\Lambda(s)=\inf_{v\in V_\Lambda}\|e_{-s}-v\|$.
Then \[
 D_\Lambda(s)=\|(I-P_\Lambda)e_{-s}\|=\sqrt{1-Q_\Lambda(s)}.
\]
By \eqref{eq:two}, $D_\Lambda(s)^2$ is a weighted average of the two
squared distances. Hence
\begin{equation}\label{eq:max}
 D_\Lambda(s)\le
 \max\big\{D_{\Lambda_0}(s/4),D_{\Lambda_1}((s+a)/4)\big\}.
\end{equation}
Choose a branch attaining the maximum in \eqref{eq:max} and take the
same branch in \eqref{eq:pass}. The new pair of points is either
$(s/4,t/4)$ or $((s+a)/4,(t+a)/4)$. In either case the difference
is $(s-t)/4$.

Repeating this $n$ times, we obtain a normalized orthogonal set
$\Lambda^{(n)}$ and points $s_n,t_n$ such that
\[
 D_\Lambda(s)\le D_{\Lambda^{(n)}}(s_n),\qquad
 Q_{\Lambda^{(n)}}(t_n)=1,\qquad s_n-t_n=4^{-n}(s-t).
\]
Since $e_{-t_n}\in V_{\Lambda^{(n)}}$ and $\supp\mu_4\subset[0,1]$,
\[
 D_\Lambda(s)\le\|e_{-s_n}-e_{-t_n}\|
   =\|1-e_{(s-t)/4^n}\|
   \le 2\pi\,|s-t|\,4^{-n}\longrightarrow0 .
\]
Thus $Q_\Lambda(s)=1$ for all $s\in\R$, and \eqref{eq:JP} applies. Conversely, if $\Lambda$ is a spectrum, then \eqref{eq:JP} gives
$Q_\Lambda(t)=1$.
\end{proof}

\begin{remark}
The equality \(Q_\Lambda(1/2)=1\) in \eqref{eq:half} cannot be
weakened to \(Q_\Lambda(1/2)\ge 1-\varepsilon\) for any
\(\varepsilon>0\). Indeed, for \(n\ge0\) put
\(\Gamma_n=\Gamma\setminus\{4^n\}\). Each \(\Gamma_n\) is a
normalized orthogonal set and is incomplete, since \(e_{4^n}\) is
orthogonal to all the remaining exponentials. On the other hand,
\(\Gamma\) is a spectrum, so \(Q_\Gamma(1/2)=1\); removing \(4^n\)
gives
\[
 1-Q_{\Gamma_n}(1/2)=|\wh\mu_4(4^n+1/2)|^2.
\]
This is positive by \eqref{eq:zeros}. Using the \((n+1)\)st factor in \eqref{eq:mu}, we get
\[|\wh\mu_4(4^n+1/2)|^2\leq\cos^2\left(\frac{2\pi(4^n+1/2)}{4^{n+1}}\right)=\sin^2(\pi/4^{n+1})\to0~(n\to\infty).\]
Thus \(Q_{\Gamma_n}(1/2)\to1\), and no
fixed positive \(\varepsilon\) suffices.
\end{remark}

\section{Two related criteria}\label{sec:other}

For a normalized orthogonal set, $Q_\Lambda(0)=1$ and $Q_\Lambda'(0)=0$
by \eqref{eq:Q}. It is natural to ask what can be said about
$Q_\Lambda''(0)$. Jorgensen and Pedersen \cite[Section~4]{JP}
considered the vanishing of $Q_\Lambda^{(2n)}(0)$ for all
$n\ge1$ in their setting. Recently, Dong, Lu, Yan and Yang
\cite[Theorems~1.2 and~1.3]{DLYY} obtained a Taylor expansion of
$Q_\Lambda$ for compactly supported measures on $\R^d$ and gave
criteria for completeness in terms of constancy on an open set and
of moment identities. On the line their characterization involves
one identity for each order $n\ge2$ \cite[Theorem~2.4]{DLYY}.
Their formula (2.10) for $n=2$ is
\begin{equation}\label{eq:moment}
 \sum_{\lambda\in\Lambda}
 \left|\int x e^{2\pi\ii\lambda x}\,\mathrm{d}\mu(x)\right|^2
       =\int x^2\,\mathrm{d}\mu(x).
\end{equation}
They used the failure of \eqref{eq:moment} to show that
$\{0\}\cup\{4^n:n\ge0\}$ is incomplete for $\mu_4$
\cite[Proposition~2.5]{DLYY}. For $\mu_4$ we show that
\eqref{eq:moment} alone suffices for completeness.

\begin{theorem}\label{thm:function}
Let $\Lambda$ be a normalized orthogonal set of $\mu_4$. Then
\[
 \Lambda\text{ is a spectrum of }\mu_4
 \quad\Longleftrightarrow\quad x\in V_\Lambda
 \quad\Longleftrightarrow\quad Q_\Lambda''(0)=0.
\]
\end{theorem}

Here $x$ denotes the function $x\mapsto x$. The two sides of
\eqref{eq:moment} are $\|P_\Lambda x\|^2$ and $\|x\|^2$, respectively.

To separate the two parts of \eqref{eq:split}, take the sum and
difference of the restrictions of $f\in L^2(\mu_4)$ to the two copies
of the Cantor set. Put
\begin{align}
 f_0(y)&=\frac12\left(f\left(\frac y4\right)
                     +f\left(\frac{y+2}4\right)\right),\notag\\
 f_1(y)&=\frac{e_{-a/4}(y)}2\left(f\left(\frac y4\right)
                     -f\left(\frac{y+2}4\right)\right).\label{eq:parts}
\end{align}
The two maps $f\mapsto f_j$ are continuous since
$\|f_0\|^2+\|f_1\|^2=\|f\|^2$ by \eqref{eq:self}. For an integer
frequency $\lambda$ the two values of $e_\lambda$ in \eqref{eq:parts}
differ by a factor $(-1)^\lambda$. Thus
\[
  e_{4k}\mapsto(e_k,0),\qquad e_{a+4k}\mapsto(0,e_k),\qquad k\in\Z .
\]
It follows by taking linear combinations and limits that
\begin{equation}\label{eq:UV}
 f\in V_\Lambda\quad\Longrightarrow\quad
 f_0\in V_{\Lambda_0},\quad f_1\in V_{\Lambda_1}.
\end{equation}

\begin{proof}[Proof of Theorem~\ref{thm:function}]
Write \(P=P_\Lambda\). Since \(0\in\Lambda\), we have \(1=e_0\in V_\Lambda\), so \(P1=1\). Because \(\mu_4\) has compact support, \(t\mapsto e_{-t}\) is smooth from \(\R\) into \(L^2(\mu_4)\), and Taylor's formula gives
\[
 e_{-t}=1-2\pi\ii t\,x+O(t^2),\qquad t\to0,
\]
where the expansion holds in \(L^2(\mu_4)\). Applying \(I-P\) and using \(1-Q_\Lambda(t)=\|(I-P)e_{-t}\|^2\), we obtain
\[
 1-Q_\Lambda(t)=4\pi^2t^2\|(I-P)x\|^2+O(t^3),\qquad t\to0,
\]
and therefore
\[
 Q_\Lambda''(0)=-8\pi^2\|(I-P)x\|^2.
\]
In particular, \(Q_\Lambda''(0)=0\) if and only if \(x\in V_\Lambda\). Thus, to establish the two equivalences in the theorem, it remains to prove that \(x\in V_\Lambda\) implies that \(\Lambda\) is a spectrum; the implication from a spectrum to \(x\in V_\Lambda\) is immediate.

Let \(\Lambda=4\Lambda_0\cup(a+4\Lambda_1)\) be the decomposition \eqref{eq:split}. For \(f(x)=x\), formulas \eqref{eq:parts} give
\[
 f_0(y)=\frac{y+1}4,\qquad f_1(y)=-\frac14 e_{-a/4}(y).
\]
By \eqref{eq:UV}, \(f_0\in V_{\Lambda_0}\) and \(f_1\in V_{\Lambda_1}\). Since \(0\in\Lambda_0\), we have \(1=e_0\in V_{\Lambda_0}\), and hence \(x=4f_0-1\in V_{\Lambda_0}\). Also \(e_{-a/4}=-4f_1\in V_{\Lambda_1}\), so \(\Lambda_1\ne\varnothing\); by \eqref{eq:split}, \(\Lambda_1\) is then a normalized orthogonal set. Since \(a/4\notin\Z\) and
\[
 Q_{\Lambda_1}(a/4)=\|P_{\Lambda_1}e_{-a/4}\|^2=1,
\]
Theorem~\ref{thm:point} shows that \(\Lambda_1\) is a spectrum. Therefore \(D_{\Lambda_1}\equiv0\), and \eqref{eq:max} yields
\[
 D_\Lambda(s)\le D_{\Lambda_0}(s/4),\qquad s\in\R.
\]
Since \(\Lambda_0\) is again a normalized orthogonal set and \(x\in V_{\Lambda_0}\), the argument can be repeated with \(\Lambda_0\) in place of \(\Lambda\). Inductively, we obtain a sequence of normalized orthogonal sets \(\Lambda^{(0)}=\Lambda,\Lambda^{(1)},\ldots\) such that \(x\in V_{\Lambda^{(n)}}\) and
\[
 D_{\Lambda^{(n)}}(u)\le D_{\Lambda^{(n+1)}}(u/4),\qquad u\in\R,\ n\ge0.
\]
Consequently, for every \(s\in\R\) and \(n\ge1\),
\[
 D_\Lambda(s)\le D_{\Lambda^{(n)}}(s/4^n)
 \le\|e_{-s/4^n}-e_0\|
 =\|e_{-s/4^n}-1\|
 \le 2\pi\,|s|\,4^{-n},
\]
where we used \(e_0=1\in V_{\Lambda^{(n)}}\) and \(\supp\mu_4\subset[0,1]\). Letting \(n\to\infty\) gives \(D_\Lambda(s)=0\) for all \(s\in\R\), hence \(Q_\Lambda(s)=1\) for all \(s\in\R\). By \eqref{eq:JP}, \(\Lambda\) is a spectrum.
\end{proof}

For a nonreal frequency $z$ the normalization can be omitted.
The condition below concerns the function $e_z(x)=e^{2\pi\ii zx}$.
It makes no use of the entire extension of $Q_\Lambda$.

\begin{theorem}\label{thm:complex}
Let $\Lambda$ be an orthogonal set of $\mu_4$ and let $z\in\C\setminus\R$.
Then
\[
 \Lambda\text{ is a spectrum of }\mu_4
 \quad\Longleftrightarrow\quad e_z\in V_\Lambda.
\]
\end{theorem}

\begin{proof}
Suppose that $e_z\in V_\Lambda$. Translating $\Lambda$ by
$-\lambda_0$, $\lambda_0\in\Lambda$, replaces $z$ by $z-\lambda_0$,
which is still nonreal. Thus we can assume that $0\in\Lambda$.

For $f=e_z$ we have
\[
 f_0=\frac{1+e^{\pi\ii z}}2\,e_{z/4},\qquad
 f_1=\frac{1-e^{\pi\ii z}}2\,e_{(z-a)/4}.
\]
Since $|e^{\pi\ii z}|\ne1$, both coefficients are nonzero. By
\eqref{eq:UV} both branches are nonempty and
\[
 e_{z/4}\in V_{\Lambda_0},\qquad
 e_{(z-a)/4}\in V_{\Lambda_1}.
\]
This is the analogue of \eqref{eq:pass} with $t=-z$. For $s\in\R$
choose a maximizing branch in \eqref{eq:max} as before. The sum $s+z$
becomes $s/4+z/4$ or $(s+a)/4+(z-a)/4$, both equal to $(s+z)/4$.
After $n$ steps, $s_n+z_n=4^{-n}(s+z)$ and $e_{z_n}\in V_{\Lambda^{(n)}}$.
Hence
\[
 D_\Lambda(s)\le D_{\Lambda^{(n)}}(s_n)
 \le\|e_{-s_n}-e_{z_n}\|=\|1-e_{(s+z)/4^n}\|\longrightarrow0,
\]
since $e_{(s+z)/4^n}\to1$ uniformly on $\supp\mu_4$.
Completeness follows from \eqref{eq:JP}. The converse is immediate.
\end{proof}

\end{document}